\documentclass[11pt]{amsart}
\usepackage[T1]{fontenc}
\usepackage{amsmath,amssymb,mathtools,microtype}
\usepackage[margin=1.12in]{geometry}
\usepackage[colorlinks=true,allcolors=blue]{hyperref}
\newtheorem{theorem}{Theorem}[section]

\newtheorem{corollary}[theorem]{Corollary}
\theoremstyle{definition}
\newtheorem{example}[theorem]{Example}
\newtheorem{remark}[theorem]{Remark}
\newcommand{\E}{\mathbb E}
\newcommand{\one}{\mathbf 1}

\newcommand{\cP}{\mathcal P}
\newcommand{\cQ}{\mathcal Q}
\newcommand{\cA}{\mathcal A}
\newcommand{\D}{\Delta}
\newcommand{\TV}{\operatorname{TV}}
\newcommand{\ip}[2]{\langle #1,#2\rangle}
\title[Stability of common averages]{Sharp stability of optimal common averages\\ in weighted sequence spaces}
\author{Abdul Rab}
\address{Department of Mathematics, Sukkur IBA University}
\date{Research draft}
\begin{document}
\begin{abstract}
For a family of weighted $\ell^p$ norms we consider the average
of least simultaneous norm onto the constants. A comparison inequality
for the excess projection norm controls the R\'enyi divergence from
any competing average to the optimizer. It yields a dimension-free
square-root modulus in the maximum logarithmic change of the weights.
Three probability vectors on four points attain this order for every
$1<p<\infty$, even with all entries bounded away from zero.
For two endpoints we prove a Lipschitz estimate under a quantitative
separation condition. We also obtain a finite certificate for compact
families, a stability bound for block projections in their endpoint
operator norms, and an example of failure of uniform continuity under additive
perturbations when overlap vanishes.
\end{abstract}
\maketitle

\section{Introduction}

Let $P_1,\ldots,P_m$ be strictly positive probability vectors on a
finite set $S$. Each vector gives a contractive average on its own
space $\ell^p(P_j)$. If one average must serve all the spaces, the
best choice depends on the whole family. The question here is how
far the coefficients of this average move when the weights change.

For a single norm, the theory of contractive projections includes
the work of Douglas \cite{Douglas} and Ando \cite{Ando}. See also the
survey of Randrianantoanina \cite{Rand}. For the simultaneous problem,
Ullah \cite{blocks} obtained a simplex formula for the optimal norm
and asked about stability of the averaging coefficients. A difficulty
is that several points of the simplex can represent the same optimal
average. An estimate for a selected simplex minimizer would therefore
require additional choices. We compare the averages directly.

The interpolation motivation is the cost of projecting an ambient
decomposition onto a prescribed subspace. We use the real method of
Lions and Peetre \cite{LP} in the conventions of Bergh and L\"ofstr\"om
\cite{BL}. Background on interpolation functors and the $K$-functional
can be found in \cite{BS,BK}. The classical change-of-measure problem
for operators was studied by Stein and Weiss \cite{SW}, and the
interpolation theory of weighted couples by Gilbert \cite{Gilbert}
and Sparr \cite{Sparr}. Here we keep the projection range fixed
while perturbing the endpoint measures. The comparison of intrinsic
and ambient decompositions also occurs for Hardy spaces
\cite{Pisier}, for measurable subspaces with opposed exponent profiles
 and for adapted sequences.
Our argument uses the common power $p$ in an essential way.

There is a useful distinction between two information radii.
In the usual R\'enyi center problem one minimizes over the
\emph{second} argument of the divergence \cite{Nak}.
Here the average occupies the \emph{first} argument. The order
matters because the divergence is asymmetric. The proof below uses
a supporting mixture of reciprocal powers of the given weights.
Its role is analogous to that of a supporting hyperplane in the
geometry of information projections \cite{Csiszar}. We give the
details since the specific comparison inequality determines both
the norm and the stability estimates.

\section{A certificate for the optimal average}
Write $n=|S|$, $q=p/(p-1)$ and $r=q-1=1/(p-1)$.
Let $\D$ denote the probability simplex on $S$.
For $c\in\D$ and a positive probability vector $P$ put
\[
 T_cf=\left(\sum_{x\in S}c(x)f(x)\right)\one,\qquad
 L_P(c)=\sum_x c(x)^qP(x)^{-r}.
\]
The norm of $T_c$ on $\ell^p(P)$ is $L_P(c)^{1/q}$ by
weighted $\ell^p$ duality \cite{Rudin}. Indeed equality follows by taking
$f(x)=(c(x)/P(x))^{q-1}$. Every projection onto the constant line
has coefficients summing to one. Replacing complex coefficients by
their absolute values divided by their sum cannot increase any norm.
For a nonempty compact family $\cP$ in the open simplex define
\[
 F_{\cP}(c)=\max_{P\in\cP} L_P(c),\quad
 M_{\cP}=\min_{c\in\D}F_{\cP}(c),\quad
 C_{\cP}=M_{\cP}^{1/q}.
\]
The minima exist by compactness. The maximum is strictly convex:
at a strict convex combination of two different vectors choose a
maximizing $P$ and use strict convexity of $L_P$ for that $P$.
Write $c_{\cP}$ for the unique minimizer. All logarithms are natural.
For probability vectors $u,v$ with $v>0$, let
\[
 D_q(u\Vert v)=r^{-1}\log\sum_x u(x)^qv(x)^{-r}.
\]
In particular $\max_{P\in\cP}D_q(c\Vert P)=r^{-1}\log F_{\cP}(c)$.

\begin{theorem}\label{cert}
There are $k\le n$ members $P_i$ of $\cP$ and positive $\lambda_i$
summing to one such that $c_*=c_{\cP}$ is positive and
\begin{equation}\label{normal}
 L_{P_i}(c_*)=M_{\cP},\qquad
 \sum_{i=1}^k\lambda_i P_i^{-r}=M_{\cP}c_*^{-r}
\end{equation}
coordinatewise. Consequently every $c\in\D$ satisfies
\begin{equation}\label{pyth}
 \max_{P\in\cP}D_q(c\Vert P)
 \ge p\log C_{\cP}+D_q(c\Vert c_*).
\end{equation}
The selected subfamily has the same optimal norm and average.
\end{theorem}
\begin{proof}
Let $\cA$ be the convex hull of the vectors $P^{-r}$.
By compactness and the finite-dimensional convex hull theorem
\cite{Rock}, $\cA$ is compact and is bounded away from every
coordinate hyperplane. For $A\in\cA$ write
\[
 Z(A)=\sum_x A(x)^{-1/r},\qquad c_A=A^{-1/r}/Z(A).
\]
Weighted H\"older gives
$1\le(\sum A c^q)^{1/q} Z(A)^{1/p}$.
Equality holds at $c_A$, and the minimum of $\sum A c^q$
is $Z(A)^{-r}$. This is the scalar minimization behind the
simplex formula of . Equivalently one can interchange
the minimum over $c$ and maximum over $A$ by Sion's theorem
\cite{Sion}. We use the first-order optimality condition for convex minimization \cite{Boyd} to identify the active weights.

Choose $A_*$ minimizing $Z$ and put $u=c_{A_*}$, $Z_*=Z(A_*)$.
Differentiating along the segment to $A\in\cA$ gives
\[
 0\le -\frac{Z_*^q}{r}\sum_x u(x)^q(A(x)-A_*(x)).
\]
Thus $\sum u^q A\le Z_*^{-r}$ for all $A$, while
$F_{\cP}(c)\ge\sum c^q A_*\ge Z_*^{-r}$ for every $c$.
This identifies $u=c_*$ and $M_{\cP}=Z_*^{-r}$.
Every positive term in a convex representation of $A_*$
must give equality in the supporting inequality. These terms
lie in the affine hyperplane $\ip{u^q}{A}=M_{\cP}$, of dimension
$n-1$. Carath\'eodory's theorem in this hyperplane reduces their
number to at most $n$. Solving $u=A_*^{-1/r}/Z_*$ for $A_*$
gives \eqref{normal}. Finally
\begin{equation}\label{excess}
 F_{\cP}(c)\ge\sum_i\lambda_i L_{P_i}(c)
 =M_{\cP}\sum_x c(x)^qc_*(x)^{-r}.
\end{equation}
Taking logarithms and using $q/r=p$ gives \eqref{pyth}.
The same lower bound holds for the selected subfamily, with
equality at $c_*$, proving the last assertion.
\end{proof}

\begin{corollary}\label{approx}
If $\max_{P\in\cP}\|T_c\|_{\ell^p(P)\to\ell^p(P)}
\le e^s C_{\cP}$, then
\[
 D_q(c\Vert c_*)\le ps,\qquad \|c-c_*\|_1\le\sqrt{2ps}.
\]
\end{corollary}
\begin{proof}
The first estimate is \eqref{pyth}. For clarity we recall the
information inequalities used for the second, cf.\ \cite{vEH}.
Jensen applied to the exponential under $c$ gives
\[
 D_q(c\Vert v)\ge\sum_{c(x)>0} c(x)\log(c(x)/v(x)).
\]
Group the latter sum on $B=\{c>v\}$ and its complement.
Convexity of $t\log t$ gives a lower bound
\[
 h(z)=z\log(z/w)+(1-z)\log((1-z)/(1-w)),
\]
where $z=c(B)$, $w=v(B)$. If $c\ne v$, then $0<w<1$.
Since $h(w)=h'(w)=0$ and $h''(z)=1/(z(1-z))\ge4$,
we get $h(z)\ge2(z-w)^2=\|c-v\|_1^2/2$,
including endpoints by continuity.
\end{proof}

\section{Multiplicative perturbations}
For two compact families define $\epsilon$ to be their Hausdorff
distance in $d(P,Q)=\max_x|\log P(x)-\log Q(x)|$. Explicitly,
every member of either family admits a member of the other within
$\epsilon$, and $\epsilon$ is the least such number.
For indexed families a uniform bound comparing matching indices
is therefore sufficient.

\begin{theorem}\label{stability}
Write $u=c_{\cP}$ and $v=c_{\cQ}$. Then
\begin{align}
 |\log C_{\cP}-\log C_{\cQ}|&\le\epsilon/p,\label{value}\\
 D_q(v\Vert u)+D_q(u\Vert v)&\le2\epsilon,\label{both}\\
 \|u-v\|_1&\le\sqrt{2\epsilon}.\label{sqrt}
\end{align}
In particular $T_u$ used on the new family has simultaneous norm
at most $e^{2\epsilon/p}C_{\cQ}$.
\end{theorem}
\begin{proof}
Matching weights in both directions gives
$e^{-r\epsilon}F_{\cQ}(c)\le F_{\cP}(c)\le
 e^{r\epsilon}F_{\cQ}(c)$ for every $c$. Minimizing proves
\eqref{value}. By \eqref{excess},
\[
 rD_q(v\Vert u)\le r\epsilon+\log M_{\cQ}-\log M_{\cP}.
\]
Interchanging the families and adding cancels the two optimum
values, proving \eqref{both}. The last inequality in the proof of
Corollary~\ref{approx} applied twice yields \eqref{sqrt}.
The norm assertion follows by comparing $F_{\cQ}(u)$ first with
$F_{\cP}(u)$ and then with $M_{\cQ}$.
\end{proof}

\begin{remark}
Total variation is half the $\ell^1$ distance. In the language
of coupling \cite{Lindvall}, \eqref{sqrt} allows the two averages
to sample the same coordinate with probability at least
$1-\sqrt{\epsilon/2}$. Indeed put $\min(u(x),v(x))$ on the diagonal
and couple the residual masses by their normalized product.
The residual supports are disjoint. If the residual mass is zero,
only the diagonal part is needed.
\end{remark}

\section{Sharpness on four coordinates}
The next construction separates the stability of the value from
that of the optimizer. All constants in its proof may depend on
$p$ and a fixed parameter $a$, but not on the perturbation size.

\begin{theorem}\label{sharp}
For every $1<p<\infty$ there are two families of three weights on
four points, depending on $t\downarrow0$, whose corresponding
logarithmic distances are $O(t^2)$ and whose optimal averages
have $\ell^1$ distance at least $ct$ for some $c>0$.
All coordinates stay uniformly positive. Consequently no uniform
exponent greater than $1/2$ is possible in \eqref{sqrt}.
\end{theorem}
\begin{proof}
Use uniform probability $\mu$ on $\{-1,1\}^2$ and write $X,Y$
for the coordinate signs. Work with densities relative to $\mu$:
a probability with density $f$ has entries $f/4$, and the loss
of a competing density $g$ is $\E_\mu g^q f^{-r}$.
Fix $0<a<1$ and set
\[
 B(s,t)=1+sX+tY,\quad
 k(s,t)=(\E_\mu B(s,t)^{-1/r})^r,\quad
 f(s,t)=B(s,t)^{-1/r}/\E_\mu B(s,t)^{-1/r}
\]
for $|s|+|t|<1$. Thus $f(s,t)^{-r}=k(s,t)B(s,t)$.
Write $K=k(a,0)=k(-a,0)$. Both families contain $f(a,0)$
and $f(-a,0)$. Their reciprocal powers average to $K$,
so the first two losses have maximum at least $K\E_\mu g^q\ge K$.
At $g=1$ both equal $K$.

The smooth function $k$ is even in $t$ and $k_s(a,0)>0$.
Indeed the derivative of $\E_\mu B(s,0)^{-1/r}$ at $a$ is
$((1-a)^{-1/r-1}-(1+a)^{-1/r-1})/(2r)>0$.
Choose $L>0$ so large that
$L k_s(a,0)>|k_{tt}(a,0)|/2$. Taylor expansion gives
\[
 k(a\pm Lt^2,t)=K+
 \left(\pm L k_s(a,0)+\tfrac12 k_{tt}(a,0)\right)t^2+o(t^2).
\]
Use $f(a-Lt^2,t)$ as third density in the first family and
$f(a+Lt^2,t)$ in the second. The first optimizer is $1$ since
its third loss there is below $K$. Smoothness of $\log f$ on a
compact neighborhood gives the asserted distance and positivity.

For the second family put $s=a+Lt^2$, $k=k(s,t)$ and
$D=Lk_s(a,0)+k_{tt}(a,0)/2>0$. At $g=1$ the maximum is
$k=K+Dt^2+o(t^2)$. Let $g_t$ be the optimal density and $V_t$ the optimal
maximum loss. We first bound $V_t$ from below by combining the
third and negative-sign constraints. Put $\lambda=a/(a+s)$.
Write $m=\E_\mu g_t^q\ge1$, $x=\E_\mu Xg_t^q$, $y=\E_\mu Yg_t^q$.
Then
\[
 V_t\ge K(m-ax),\qquad V_t\ge k(m+sx+ty).
\]
Eliminating $x$ gives
\[
 V_t\ge H_t(m+\lambda ty),\qquad
 H_t=\left(\lambda/k+(1-\lambda)/K\right)^{-1}.
\]
For a strict comparison with $H_t$ we use the trial density $g=1+zt^2X-htY$. For fixed $z,h$ it is positive for small $t$ and has mean one. Write $B_h=q(q-1)h^2/2$.
Taylor expansion now gives the three losses, in the order
positive, negative, third, as $K$ plus $t^2$ times
\[
 K(B_h+qaz),\qquad K(B_h-qaz),\qquad
 D+K(B_h+qaz-qh)
\]
up to $o(t^2)$. Take $0<h<D/(Kq)$ sufficiently small that
$B_h<qh/2$ and set $z=(Kqh-D)/(2Kqa)<0$.
The last two coefficients coincide and exceed the first.
Their common value is $D/2+K(B_h-qh/2)<D/2$.
Since $\lambda\to1/2$, $H_t=K+(D/2)t^2+o(t^2)$.
Thus $V_t\le H_t-c_1t^2$ for some $c_1>0$ and all small $t$.
The lower bound forces $|y|\ge c_2 t$.
Finally $0\le g_t\le4$ and $\E_\mu Y=0$, so
\[
 |y|\le\E_\mu|g_t^q-1|\le q4^{q-1}\E_\mu|g_t-1|.
\]
The last expectation is precisely the distance between the two
probability vectors. This proves the assertion.
\end{proof}

\section{Two endpoints and local Lipschitz continuity}

The preceding examples approach a family in which two members
coincide. For pairs, a quantitative separation condition suffices
for Lipschitz continuity. We use the elementary curvature argument
behind perturbation estimates for strongly convex programs
\cite{Bonnans}. The constants below are deliberately explicit.

\begin{theorem}\label{pair}
Let $(P_0,P_1)$ and $(Q_0,Q_1)$ be two pairs on $S$ with all entries
at least $\alpha>0$. Suppose $\|P_0-P_1\|_1\ge\sigma>0$.
Put $e=\max_j\|P_j-Q_j\|_\infty$, $b=1/r$,
$U=\alpha^{-r}$, $L=r\alpha^{-r-1}$ and
\[
 \mu_0=b(b+1)U^{-b-2}r^2\sigma^2/n,\qquad
 B_0=nbL(2+(b+1)U).
\]
Then the two optimal probability vectors satisfy
\[
 \|c_{\cP}-c_{\cQ}\|_1
 \le (2b/\alpha)(L+UB_0/\mu_0)e .
\]
\end{theorem}
\begin{proof}
Set $A_j=P_j^{-r}$, $A(t)=(1-t)A_0+tA_1$ and
$Z_P(t)=\sum A(t)^{-b}$ on $[0,1]$. Use tildes for $Q$.
All reciprocal powers lie in $[1,U]$ and
$\|A_j-\widetilde A_j\|_\infty\le Le$.
With $\Delta=A_1-A_0$ we have
\[
 Z_P''(t)=b(b+1)\sum_x A(t,x)^{-b-2}\Delta(x)^2
 \ge b(b+1)U^{-b-2}r^2\sigma^2/n.
\]
Indeed $|u^{-r}-v^{-r}|\ge r|u-v|$ on $(0,1]$ and
$\|\Delta\|_2^2\ge\|\Delta\|_1^2/n$.
In $Z'_P(t)=-b\sum A(t)^{-b-1}\Delta$ the two factors
change by at most $(b+1)Le$ and $2Le$ respectively.
Their absolute values are bounded by $1$ and $U$. Thus
$\sup|Z'_P-Z'_Q|\le B_0e$.

Let $s,t$ minimize $Z_P,Z_Q$ respectively. The endpoint-inclusive
optimality conditions are $Z'_P(s)(t-s)\ge0$ and
$Z'_Q(t)(s-t)\ge0$. It follows that
\[
 \mu_0|t-s|^2\le (Z'_P(t)-Z'_P(s))(t-s)
 \le B_0e|t-s|.
\]
Consequently $\|A(s)-\widetilde A(t)\|_\infty\le Le+UB_0e/\mu_0$.
The map $u\mapsto u^{-b}$ is $b$-Lipschitz on $[1,U]$,
and each resulting sum is at least $n\alpha$.
For positive vectors $x,y$, addition and subtraction of
$y/\|x\|_1$ show that normalization increases their distance by
at most the factor $2/\|x\|_1$. Applying the formula for $c_A$
in Theorem~\ref{cert} proves the result.
\end{proof}

\section{From coefficients to interpolation operators}

Let $\Omega$ be a countable disjoint union of finite blocks $B_k$.
At endpoint $j=0,1$ let $X_j=\ell^p(w_j)$ with strictly positive
weights, let $W_{jk}=\sum_{B_k}w_j$, and put
$P_{jk}=w_j|_{B_k}/W_{jk}$. Write $Y_j$ for the block constants
in $X_j$. Define $T$ by using the optimal average $u_k$ of the
pair $(P_{0k},P_{1k})$ on block $k$. Define $\widetilde T$
similarly from $Q_{jk}$, and write $v_k$ for its coefficients.
The following estimate measures both operators in the original
norms. The additional comparability assumption controls the effect
of rare coordinates.

\begin{theorem}\label{block}
Suppose $d(P_{jk},Q_{jk})\le\epsilon$ for every $j,k$.
Assume on each block that the ratio of either original probability
to the other is at most $D$. Set $D'=De^{2\epsilon}$ and
$B=D^2+e^\epsilon (D')^2$. Then
\[
 \|T-\widetilde T:X_j\to X_j\|
 \le B^{1/p}(2\epsilon)^{1/(2q)}=:A_\epsilon.
\]
For each $0<\theta<1$, $0<l\le\infty$ one also has
\[
 \|(T-\widetilde T)f\|_{(Y_0,Y_1)_{\theta,l}}
 \le A_\epsilon\|f\|_{(X_0,X_1)_{\theta,l}} .
\]
\end{theorem}
\begin{proof}
Suppress $k$. For any convex mixture $A$ of $P_i^{-r}$,
$A^{-1/r}$ lies coordinatewise between the smallest and largest
probabilities. More precisely, for fixed $j$ the upper bound
$A^{-1/r}\le D P_j$ and the lower bound
$\sum A^{-1/r}\ge1/D$ give $u\le D^2 P_j$.
The perturbed pair has ratio at most $D'$, so
$v\le (D')^2 Q_j\le e^\epsilon(D')^2P_j$. Thus
\[
 \sum_x |u(x)-v(x)|^qP_j(x)^{1-q}
 \le B^{q-1}\|u-v\|_1\le B^{q-1}\sqrt{2\epsilon}.
\]
This is the $q$th power of the block operator norm of the
difference, by duality. The bounds on $u,v$ also give finite
uniform norms for the separate projections. Multiplication by
$W_{jk}$ in the $p$th power of the endpoint norm and summation
over $k$ prove the endpoint estimate.

For a pair $Z$ write
$K(t,f;Z)=\inf_{f=g+h}(\|g\|_{Z_0}+t\|h\|_{Z_1})$.
Apply $T-\widetilde T$ to each decomposition and take the infimum.
This gives
$K(t,(T-\widetilde T)f;Y)\le A_\epsilon K(t,f;X)$.
Multiplication by $t^{-\theta}$ and the $L^l(dt/t)$ quasi-norm
prove the claim, including the supremum convention. This argument
also covers $l<1$ since it only uses monotonicity of the quasi-norm,
as in the real method for quasi-normed spaces \cite{Holmstedt}.
\end{proof}

\section{Additive errors and small overlap}

Suppose now that $\cP=(P_i)_{i=1}^m$ and
$\cQ=(Q_i)_{i=1}^m$ are indexed families. Put
$\delta_{\cP}=\sum_x\min_i P_i(x)$ and define $\delta_{\cQ}$
similarly. A uniform lower bound on the individual coordinates
is unnecessary for continuity in total variation.

\begin{theorem}\label{add}
Suppose $\delta_{\cP},\delta_{\cQ}\ge d>0$ and put
\[
 \eta=d^{-1/p}\sum_i\TV(P_i,Q_i)^{1/p},\qquad
 \TV(P,Q)=\tfrac12\|P-Q\|_1 .
\]
For $0\le\eta<1$,
\[
 \|c_{\cP}-c_{\cQ}\|_1
 \le 2\eta+2\sqrt{p\log(1/(1-\eta))}.
\]
\end{theorem}
\begin{proof}
Writing $H=\min_i P_i$, the trial vector $H/\delta_{\cP}$
has $i$th loss at most $\delta_{\cP}^{1-q}$ because
$H^qP_i^{1-q}\le H$. Thus both projection norms are at most
$d^{-1/p}$. Let $u=c_{\cP}$ and set
\[
 h(x)=\min\left(1,\min_i (Q_i(x)/P_i(x))^{1/p}\right),
 \qquad z=\sum_x u(x)h(x).
\]
For $0<t<1$, $(1-t^{1/p})^p\le1-t$ since $t^{1/p}\ge t$.
Using the maximum bounded by the sum and weighted H\"older,
\[
 1-z\le\sum_i\sum_x u(x)(1-(Q_i(x)/P_i(x))^{1/p})_+
 \le C_{\cP}\sum_i\left(\sum_x(P_i(x)-Q_i(x))_+\right)^{1/p}
 \le\eta.
\]
As $q/p=r$, one has $h^q Q_i^{-r}\le P_i^{-r}$ for every $i$.
Hence $w=uh/z$ has simultaneous norm on $\cQ$ at most
$C_{\cP}/(1-\eta)$. Interchanging the pairs also gives
$C_{\cP}\le C_{\cQ}/(1-\eta)$. Corollary~\ref{approx}
applied to $w$ yields $\|w-c_{\cQ}\|_1\le
2\sqrt{p\log(1/(1-\eta))}$. Finally
$\|u-uh\|_1=\|uh-w\|_1=1-z$. The triangle inequality finishes
the proof.
\end{proof}

\begin{example}[Failure of a uniform additive modulus]\label{failure}
For $0<t<1/2$ compare the binary pairs
\[
 ((1-t,t),(t,1-t)),\qquad
 ((1-t,t),(t^2,1-t^2)).
\]
The largest endpoint total variation is $t-t^2$. Both overlaps
tend to zero. By symmetry the first optimum is $(1/2,1/2)$.
For the second pair the trial vector $(0,1)$ has maximum loss
$t^{-r}$. If the optimal first coordinate is $z$, the second
endpoint alone contributes at least $z^qt^{-2r}$.
Thus $z\le t^{r/q}=t^{1/p}$ and the distance between optimizers
tends to one. This shows why a uniform bound over all positive
weights cannot depend only on additive error.
\end{example}

\begin{example}[A grouped three-category average]
The discrete forecast audit in \cite{audit} records the outcomes
below, equal to and above a forecast. For two groups take probability
profiles $(a,b,c)$ and $(c,b,a)$ with $a,b,c>0$, $a+b+c=1$.
By symmetry and convexity of $Z$, the equal mixture of reciprocal
powers is minimizing. The common average therefore has coefficients
\[
 \frac{(h,b,h)}{2h+b},\qquad h=((a^{-r}+c^{-r})/2)^{-1/r}.
\]
If one category in each profile is revised by moving at most $s$
units of probability to another category, each total variation
change is at most $s$. The new overlap is at least
$b+2\min(a,c)-2s$ since binary-family overlap equals one minus total
variation. For positive revised profiles, Theorem~\ref{add} applies
with this lower bound as $d$ whenever $d>0$ and $2(s/d)^{1/p}<1$.
The coefficients describe an averaging operator on category scores.
They carry no guarantee about sequential testing errors.
\end{example}

\section{Further questions}
Theorem~\ref{sharp} uses a third endpoint approaching a redundant
constraint. For two endpoints, Theorem~\ref{pair} loses uniformity
both at small coordinates and at small separation. It remains to
determine whether a dimension-free Lipschitz bound in logarithmic
distance holds for all pairs. A second question is the sharp
additive modulus at fixed overlap. The trimming argument in
Theorem~\ref{add} gives order $s^{1/(2p)}$ for fixed family size
and maximal total variation $s$. The four-point example rules out
powers greater than $1/2$ even on uniformly positive families.
These exponents leave a gap for each $p>1$.

\section*{Use of generative artificial intelligence}
OpenAI's ChatGPT assisted with the literature search, formulation
of the results, development of the proofs, writing of the manuscript
and preparation of the \LaTeX{} source.

\end{document}